\documentclass[11pt]{article}
    
\usepackage{amsmath,amsfonts,amsthm,amscd,amssymb,graphicx}
\usepackage{mathabx}

\usepackage[utf8]{inputenc}

\usepackage{subfigure}
\usepackage{xcolor}

\numberwithin{equation}{section}

\usepackage{hyperref}

\newtheorem{theorem}{Theorem}[section]

\newtheorem{lemma}[theorem]{Lemma}

\newtheorem{proposition}[theorem]{Proposition}

\newtheorem{assumption}[theorem]{Assumption}

\newcommand{\RR}{\mathbb{R}}

\newcommand{\cO}{\mathcal{O}}

\newcommand{\cL}{\mathcal{L}}

\newcommand{\DD}{\mathbb{D}}

\begin{document}

%

\title{Tensorization Defect in Meanfield Regimes}

\author{
Toan T. Nguyen\thanks{Penn State University, Department of Mathematics,
	State College, PA 16802, USA.
	Email: \texttt{nguyen@math.psu.edu}. 
}
}

\maketitle

\vspace{-.2in}

\begin{center}
\textit{In memory of Claude Bardos, my dear friend and collaborator.} 
\end{center}
\vspace{.1in}

\begin{abstract}
		
In this work, we introduce an $L^2$ framework to establish the propagation of chaos in the meanfield limit of a large system of deterministic or stochastic interacting particles. The framework exploits the orthogonality of {\em Tensorization Defect} measures that naturally arise due to the conservative nature of mutual two-body interactions, leading to an energy cancellation and a chaotic approximation in the strong $L^1$ topology with the optimal size of chaos, without having to deal with marginal functions and their BBGKY hierarchies. To illustrate its versatility, we employ the framework to study many-particle systems with singular interactions and Kac's programs in deriving Boltzmann and Landau equations with spatially delocalized collisions for the full range of physically relevant interaction potentials. Notably, our abstract framework rests solely on an $L^2$ boundedness of the {\em defect of two-body interactions}, which is explicitly computed in terms of the given pair interaction potentials and the one-body emergent kinetic theory, and therefore its applicability may be rapidly tested to related microscopic models.

\end{abstract}




\section{Introduction}


As a major part of Hilbert's sixth problem on the axiomatization of physics, we rigorously justify the emergence of kinetic theory and the propagation of chaos in the meanfield limit of a large system of identical interacting particles. Specifically,  let $z_{[N]} =(z_1,\cdots,z_N)$ be the position and momentum of interacting particles in the phase space $\DD^N$, with $\DD = \mathbb{T}^d_x \times \RR^d_v$ or $\DD = \RR^d_x \times \RR^d_v$, and let $F_N(t,z_{[N]})$ be their probability density distribution evolving in time. The $N$-particle dynamics can be described through the many-particle Liouville's master equation 
\begin{equation}\label{NLiouville}
(\partial_t + \cL_N)F_N =0 \end{equation} 
where $\cL_N$ denotes the linear operator that describes pair interactions between particles. The physical applications we have in mind include the microscopic Newtonian dynamics of a large system of interacting particles with or without independent Brownian noises and the Kac's programs for stochastic jump and diffusion processes in deriving Boltzmann and Landau equations with spatially delocalized collisions, where the master equation \eqref{NLiouville} is the classical Livouville or Kac's master equations in the phase space $\DD^N$.  

In the meanfield regimes, kinetic theory emerges to describe the dynamics of one ``typical'' particle that is expected to statistically retain the collective physical effect of all $N$ particles, and the goal is therefore to capture this rigorously. Mathematically speaking, this amounts to establish the chaotic approximation 
\begin{equation}\label{chaos}
F_{N}(t) \approx f(t)^{\otimes N}, \qquad \forall t\ge 0,
\end{equation}
in some suitable sense, where $f(t)$ represents the one-particle {\em emergent kinetic theory}. This would address whether many-body particles remain approximately tensorized or statistically independent as time evolves. In case when particles are independent, the dynamics of $f(t)$ arises naturally through the law of large numbers which replaces the empirical force experienced by each individual particle by its mean-field average. For an interacting gas, particles are however no longer independent (due to pair interactions), and the law of large numbers becomes a central mathematical subject in justifying the physics. Two-body interactions may lead to non trivial correlations between particles beyond the meanfield theory. 

To measure the error of approximating the genuine many-body probability measure $F_N(t) dz_{[N]}$ by the tensorized product measure $d\mu_{[N]}(t) =f(t)^{\otimes N}dz_{[N]}$, we introduce the following {\em Tensorization Defect} 
\begin{equation}\label{defectL} 
	\begin{aligned}
	R_N(t) := \frac{1}{f(t)^{\otimes N}}(\cL_N - \cL_f^{\otimes N}) f(t)^{\otimes N} 
\end{aligned}
\end{equation}
where $\cL_f$ denotes the one-particle meanfield operator in the emergent kinetic theory. In particular, $(\partial_t + \cL_f)f=0$. This tensorization defect plays a central role in the present framework. To facilitate its applicability, we shall first formulate the precise assumptions that the framework requires.  

\begin{assumption}\label{assmp-main}
Fix a $T>0$. The tensorization defect \eqref{defectL} can be expressed in terms of the defect of two-body interactions:
\begin{equation}\label{assumpRN}
R_N = \frac{1}{N-1}\sum_{i\not =j}V_{i,j}
\end{equation}
where $V_{i,j}$ satisfies the orthogonality conditions $\int_{\DD} V_{i,j}\; d\mu_i = \int_{\DD}V_{i,j}\;d\mu_j =0$, and $V_{i,j}$ is bounded in $L^\infty(0;T; L^2_\mu(\DD^2))$ for any $i\not=j$. 
\end{assumption}

In meanfield regimes, particles in microscopic systems typically interact mutually through many-body linear operator $\cL_N = \frac{1}{N-1}\sum_{i\not =j}\cL_{i,j}$, and hence, the expression \eqref{assumpRN} is immediate. As a result, the orthogonality of tensorization defect turns out to be rather natural due to the conservative nature of two-body interactions, see \eqref{defectL}. Essentially, this is due to the fact that the average of two-body interaction operator $\cL_{i,j} f^{\otimes 2}$ exactly defines the meanfield operator $\cL_f[f]$. Our framework therefore rests on the $L^2$ boundedness of $V_{i,j}$ made in Assumption \ref{assmp-main}, which, as will be clear below, dictates the state of the art on this topics. In addition, we also need the following assumption. 

\begin{assumption}
\label{assump-EE}
Fix a $T>0$. For any smooth solutions $\Phi_N$ to the dual Liouville's master equation $(\partial_t+\cL^*_N) \Phi_N =0$, there hold
\begin{itemize}

\item Maximum Principle: $\sup_{t\in [0,T]}\| \Phi_N(t)\|_{L^\infty} \lesssim \|\Phi_N(T)\|_{L^\infty}$. 

\item Energy Inequality: 

\begin{equation}\label{idEEPhiN}
	\frac{d}{dt} \int_{\DD^N} |\Phi_N|^2 \; d\mu_{[N]}  \ge \int_{\DD^N} R_N |\Phi_N|^2 \; d\mu_{[N]}
\end{equation}
for $t\in (0,T)$, where $R_N$ denotes the tensorization defect \eqref{defectL}.

\end{itemize}

\end{assumption}   

Both the maximum principle and energy inequality are in fact natural for physically relevant microscopic models such as Liouville and Kac's master equations which we will detail in Section \ref{sec-detail} below. In applications, we in fact have an energy identity with a nonnegative dissipation term, however an inequality will be sufficient for the present analysis. Note that the dual Liouville's master equation will be solved backward in time from the terminal time $t=T$ to the initial time $t=0$, and hence the energy inequality \eqref{idEEPhiN} controls precisely the rate of energy dissipation. 

We are now ready to state our main results of this work. 

\begin{theorem}[Propagation of chaos]\label{theo-grand} Let $d\ge 2$, $T>0$, and let $f(t)$ be the emergent kinetic solution with $\int_\DD f_0\; dz =1$ so that Assumptions \eqref{assmp-main}-\eqref{assump-EE} hold. 
Take any solution $F_N(t)$ to the Liouville's master equation \eqref{NLiouville} with initial data $F_N(0)$ satisfying $\int_{\DD^N} F_N(0) \; dz_{[N]}=1$ and 
	\begin{equation}
		\label{data} \sup_N \int_{\DD^N} \frac{|F_N(0)|^2}{f_0^{\otimes N}} \; dz_{[N]} < \infty.
	\end{equation}	
Then, there is a universal constant $C_T$ so that for any $k\ge 1$, the $k^{th}$-marginal functions $F_{N,k}(t)$ satisfy 
\begin{equation}\label{mainchaos}
\sup_{t\in[0,T]}\| F_{N,k} (t) -f(t)^{\otimes k}\|_{L^1(\DD^k)} \le C_T \Big[  \frac{k}{N}+ \epsilon_N^2 \Big]^{e^{-C_T}}
\end{equation}
uniformly in $N\ge 2$, where $\epsilon_N = \|V_{1,2}\chi_{\{|V_{1,2}|\ge N^{1/8}\}}\|_{L^2_{loc}(\DD^2)} \to 0$ in the limit of $N\to \infty$. In particular, the propagation chaos holds for any $k^{th}$ marginals with $k = o(N)$ in the meanfield limit. 
\end{theorem}

We stress that Theorem \ref{theo-grand} doesn't require to specify the structure of Liouville's master equations \eqref{NLiouville} nor the nature of their microscopic pair interactions, but the two Assumptions \eqref{assmp-main}-\eqref{assump-EE}. In practice, we shall prove the exact statement of Theorem \ref{theo-grand} for the Newtonian dynamics and Kac's programs for deriving Boltzmann and Landau equations. Before getting into the specific, we observe that the propagation of chaos \eqref{mainchaos} is essentially the strongest possible convergence that one would hope for, including the strong $L^1$ convergence and the optimal size of chaos $k = o(N)$, for rather general initial data that need not to be exactly factorized, see \eqref{data}. The propagation of chaos holds in an arbitrarily large time interval $[0,T]$ as long as the underlying kinetic theory exists and the defect of two-body interactions $V_{i,j}$ remains finite in $L^2_\mu(\DD^2)$. In particular, this rigorously derives the kinetic theory from the microscopic dynamics, including the Vlasov, Vlasov-Fokker-Planck, Boltzmann, and Landau equations with spatially delocalized collisions, in an arbitrarily long time.  

One of the novelties of this work lies in the simplicity and versatility of the $L^2$ framework being introduced, which allows us, in this unified and direct way, to reach and go beyond the current state of the art on this topic, without having to deal with BBGKY hierarchies either for direct or dual cumulants. Our framework exploits the orthogonality of {\em tensorization defect measures} that leads to an energy relaxation of bounded observables, thus yielding the strong $L^1$ convergence for the marginals, which may be of general interest. Notably, our framework reduces to study the defect of two-body interactions that involve only the given interaction kernels and the one-body kinetic theory. Namely, the state of the art on the subject rests on the $L^2$ boundedness of this two-body interaction defect. To illustrate the framework's versatility, we shall now provide a few of examples, which are a direct application of Theorem \ref{theo-grand}. We believe that the framework will be found useful in various other applications.

\subsection{Newtonian dynamics}

Our first example concerns with the Newtonian dynamics of interacting particles $\{(x_i(t), v_i(t))\}_{i=1}^N$ in the phase space $\DD^N$, either with or without independent Brownian noises in velocity variables, which interact weakly through anti-symmetric pair interactions $K(x_i-x_j)$. The probability density distribution $F_N(t,z_{[N]})$ solves the Liouville equation \eqref{NLiouville} with $N$-particle transport-diffusion operator 
\begin{equation}\label{defcLN}
	\cL_N = \sum_{i=1}^N v_i \cdot \nabla_{x_i} +  \frac{1}{N-1}\sum^N_{i\not =j} K_{i,j}\cdot \nabla_{v_i} - \nu \sum_{i=1}^N \Delta_{v_i},
\end{equation}
with $K_{i,j} = K(x_i-x_j)$, where $\sqrt{2\nu}$ is the Brownian noise amplitude that acts on the particle velocity variables. In this paper, we allow both $\nu =0$ (deterministic particles) and $\nu>0$ (stochastic particles). The emergent kinetic theory, upon replacing the empirical force by its mean-field average, is the following nonlinear Vlasov and Vlasov-Fokker-Planck equation
\begin{equation}\label{Vlasov}
	(\partial_t + \cL_f) f =0, \qquad \cL_f =v\cdot \nabla_x + K[f] \cdot \nabla_v - \nu \Delta_v,\quad K[f] = K\star_x \rho_f.
\end{equation}

The study of mean-field limits for the Newtonian dynamics is a classical subject, starting from the pioneering works \cite{McKean, BH, Dob} that treat smooth interaction kernels; see also the excellent surveys \cite{Golse, Jabinsurvey} on the subject. The problem has recently been studied intensively, focusing on singular interaction kernels. For the first order particle systems, the full range of Riesz-type singular kernels has been treated and better understood (e.g., \cite{Serfaty, JabinWang, Guillin}), however for the second order particle systems, the problem remains largely open. Notably, there is a series of important works \cite{Jabin,BJS,Jabin2, Jabin3, Jabin4} that take the initiative to treat a large class of singular interaction kernels, including square-integrable interactions. Their main analysis rests on the BBGKY hierarchies either for direct or dual cumulants. 

We shall now show that our framework applies, thus yielding the essentially strongest possible convergence with the optimal size of chaos, for the same class of singular interactions. Precisely, our main results read as follows.
 
\begin{theorem}\label{theo-main1} Let $d\ge 2, \nu\ge 0,$ $T> 0$, and let $K(x)$ be the pair interaction so that $K(-x)=-K(x)$. Let $f(t)$ be the nonnegative solution to the Vlasov-Fokker-Planck equation \eqref{Vlasov} so that 
	\begin{equation}\label{boundK12} 
\sup_{t\in [0,T]} \iint_{\DD^2} |K(x_1-x_2)\cdot \nabla_{v_1}\log f(t,z_1)|^2 f(t,z_1)f(t,z_2) \; dz_1dz_2 <\infty. 
\end{equation}	
Then, Theorem \ref{theo-grand} holds for the Newtonian dynamics \eqref{NLiouville}-\eqref{defcLN}. 
\end{theorem}

Note that no additional assumption on the pair interaction $K(x)$ is required, but the condition \eqref{boundK12}, which may be of an independent interest. An immediate sufficient assumption which ensures the validity of \eqref{boundK12} is that  
$K\in L^2 + L^\infty$ and $f(t)$ satisfies 
	\begin{equation}\label{assumpVlasov} 
\sup_{t\in [0,T]}\|\rho_f(t)\|_{L^\infty}+ \sup_{t\in[0,T]}\int \frac{|\nabla_{v} f(t,z)|^2}{f(t,z)} \; dz < +\infty. 
\end{equation}	
In particular, we obtain the meanfield limits with square-integrable interactions, recovering the earlier works \cite{Jabin,BJS,Jabin2, Jabin4}. Finally, we also mention our recent work with P. T. Nam \cite{NamToan} where we go beyond square-integrable interactions to treat the full range of sub-Coulomb interactions with vanishing Brownian noises. See also \cite{Jabin3} which treats the physical Coulomb interaction in 2D, and \cite{DP-17} which allows Coulomb interactions with a vanishing cut-off.  

\subsection{Boltzmann-Kac's program}

Our second example concerns with Kac's program \cite{Kac} in his derivation of Boltzmann equations with spatially delocalized collisions from stochastic jump processes instead of from Newtonian dynamics with binary hardcore interactions. Specifically, we consider particles in the phase space $\DD^N$, with $\DD = \mathbb{T}^d_x\times \RR^d_v$, whose probability density distribution $F_N(t,z_{[N]})$ satisfies the Kac's master equation \eqref{NLiouville} with 
\begin{equation}\label{defcLN2}
\begin{aligned} 		
	\cL_N &= \sum_{i=1}^N v_i \cdot \nabla_{x_i} - \frac1{N-1}\sum_{i\not =j}^N \cL_{i,j},
\\
\cL_{i,j}F_N &= \kappa_{i,j}\int_{\mathbb{S}^{d-1}} B(v_{i,j}\cdot \omega) \Big[ F_N(z_{[N]}^{i,j}) - F_N(z_{[N]})\Big] \; d\omega  
\end{aligned}
\end{equation}
in which $z_{[N]}^{i,j}$ denotes the vector $z_{[N]}$ with velocity variables $v_i,v_j$ replaced by $v_i', v_j'$, respectively. Here, $v_{i,j} = v_i - v_j$,
$v_i' = v_i - (v_{i,j}\cdot \omega) \omega$, and $v_j' = v_j + (v_{i,j}\cdot \omega) \omega$. In \eqref{defcLN2}, $\kappa_{i,j} = \kappa(x_i-x_j)$ denotes the spatial delocalization kernel, and $B(v_{i,j}, \omega)$ is the collision kernel that accounts for the microscopic pair interaction between particles $i$ and $j$. Of interest is to establish the meanfield limit of $N\to \infty$, where the emergent kinetic theory is the Boltzmann equations with spatially delocalized collisions, namely    
\begin{equation}\label{Boltzmann} 
(\partial_t + \cL_f) f = 0, \qquad \cL_f[g] =v \cdot \nabla_x g  -2Q(g,f) \end{equation}  
where 
$$Q(f,g)(z_1) =  \iint \kappa_{1,2}B(v_{1,2}\cdot \omega) \Big[ f(z_1')g(z_2') - f(z_1)g(z_2)\Big] \; d\omega dz_2. 
$$
Here and in what follows, the spatial delocalization kernel $\kappa(x)$ is nonnegative and symmetric, and the interaction kernel $B(v_{12}\cdot \omega)$ is of the form 
$B(v_{1,2},\omega)=b(\omega)|v_{1,2}|^\gamma$ for some nonegative function $b(\cdot)\in L^1(\mathbb{S}^2)$ and for $\gamma\in [-3,1]$ that covers the full range of physically relevant interacting potentials from very soft to hard-sphere interactions. In the case when $\kappa \equiv 1$, we recover the spatially homogeneous Boltzmann equations.  

The Kac's program in deriving spatially homogeneous Boltzmann equations was proposed in the poineering work of Kac \cite{Kac}, and was rigorously established in the breakthrough work by Mischler-Mouhot \cite{MischlerMouhot}. In particular, propagation of chaos and meanfield limits were established for the case of hard spheres ($\gamma=1$) and non-cutoff Maxwell molecules ($\gamma=0$) in their original work \cite{MischlerMouhot}, which has recently been extended to cover the full range of interacting potentials $\gamma \in (-3,1]$, see, e.g., \cite{Norris, Heydecker,Fournier, Tabary}.  We also mention the work \cite{PPS}, which in particular concerns with a quantitative convergence rate of cumulants and the possible size of chaos $k = o(\sqrt N)$, for bounded interaction kernels. Of particular interest is to derive the Boltzmann equations with hard-sphere interactions, though left open in \cite{PPS}. 

The proposal to include spatial delocalization kernels goes back to the classical works by Morgenstern \cite{Mor} and Povzner \cite{Pov}, which was then popularized thanks to the works in \cite{Cer83, Pulv}. Quantitative propagation of chaos with bounded collision rates was also obtained in \cite{Graham}. We shall now show that our framework applies, thus yielding the strong $L^1$ convergence with the optimal size of chaos for the full range of physically relevant interacting potentials. Precisely, our main results read as follows.

\begin{theorem}\label{theo-main2} Let $d\ge 2,$ $T> 0$, and let $\kappa(x), B(\theta)\ge 0$ be the spatial delocalization and interaction kernels so that $\kappa(-x)=\kappa(x)$ and $B(-\theta)=B(\theta)$. 
Let $f(t)$ be the nonnegative solution to the Boltzmann equation \eqref{Boltzmann} so that 
	\begin{equation}\label{boundBV12} 
\sup_{t\in [0,T]}\iint_{\DD^2}
	\frac{| \cL_{1,2} f^{\otimes 2}|^2}{f(t,z_1)f(t,z_2)} \; dz_1 dz_2 < \infty,
	\end{equation}	
with the two-body interaction operator $\cL_{1,2}$ defined as in \eqref{defcLN2}. 
Then, Theorem \ref{theo-grand} holds for the Kac's program \eqref{NLiouville}-\eqref{defcLN2}, yielding the Boltzmann equations with spatially delocalized collisions in the meanfield limit. 
\end{theorem}

Note that we do not require any structural assumption on the interaction kernel $B(\theta)$, except the non-negativity for the maximum principle and the energy inequality to hold. However, we stress that the requirement on the interaction kernel rests on the fact that the Boltzmann solution exists with the boundedness condition \eqref{boundBV12}. To end the section, we provide an immediate sufficient condition which ensures the validity of \eqref{boundBV12}, for the full range of physically relevant interaction potentials, and hence the propagation of chaos in the meanfield limit. Precisely, we obtain the following result. 

\begin{lemma}\label{lem-Boltz} Let $d\ge 2,$ $T> 0$, $\kappa\in L^2 + L^\infty$, and $B(v_{1,2},\omega)=b(\omega)|v_{1,2}|^\gamma$ with $b\ge 0$, $b(\cdot)\in L^1(\mathbb{S}^{d-1})$, and
	$\gamma >-2-\frac{d}{2}$. Assume that the Boltzmann equations \eqref{Boltzmann} have nonnegative solutions $f(t)$ satisfying 
	\begin{equation}\label{assumpBoltzmann} 
ce^{-\beta_1|v|^2 } \le f(t,z)\le Ce^{-\beta_2|v|^2}
\end{equation}	
for some positive constants $c,C,\beta_1,\beta_2$ so that $\beta_2\le \beta_1 < 2\beta_2$. In the case when $\gamma \le -d/2$, we assume in addition that 
\begin{equation}\label{assumpsing} 
\sup_{t\in [0,T]}\| \partial_v^2 \log f(t)\|_{L^\infty_z} <\infty.\end{equation}	
Then, the condition \eqref{boundBV12} holds. 
\end{lemma}

The proof of Lemma \ref{lem-Boltz} will be  given in Appendix \ref{app-lems}. The main results in particular cover the full range of physically relevant values of $\gamma \in [-3,1]$ from very soft potentials to hard sphere interactions (we in fact allow $\gamma$ to be arbitrarily large subject to the existence of such a one-body Boltzmann theory). However, we do not make any attempts to optimize the regularity constraints on the Boltzmann solutions, which may be of an independent interest.  

\subsection{Landau-Kac's program}

Our third example concerns with Kac's program \cite{Kac} for stochastic diffusion processes in deriving Landau equations with spatially delocalized collisions in the phase space $\DD = \mathbb{T}^d_x\times \RR^d_v$. In this case, the probability density distribution $F_N(t,z_{[N]})$ satisfies the Kac's master equation \eqref{NLiouville} with many-body linear operator 
\begin{equation}\label{defcLN3}
	\begin{aligned}
		\cL_N = \sum_{i=1}^N v_i \cdot \nabla_{x_i}- \frac1{N-1}\sum_{i\not =j}^N \cL_{i,j},
, \qquad\cL_{i,j} = \kappa_{i,j}(\nabla_{v_i}-\nabla_{v_j}) \cdot a(v_{i,j}) (\nabla_{v_i}-\nabla_{v_j}) 
	\end{aligned}
\end{equation}
with $v_{i,j} = v_i - v_j$, where $\kappa_{i,j} = \kappa(x_i-x_j)$ denotes the spatial delocalization kernel and $a(v)$ is the interaction kernel. Typically, $a(v) = |v|^{\gamma+2} (\mathbb{I} - \frac{v\otimes v}{|v|^2})$ with $\gamma \in [-3,1]$, including the physical Coulomb interaction in dimension three. In the meanfield limit, the emergent kinetic theory is the Landau equations with spatially delocalized collisions, namely 
\begin{equation}\label{Landau} 
(\partial_t + \cL_f) f = 0, \qquad \cL_f[g] = v\cdot \nabla_x g -2Q_L(g,f)
\end{equation}  
where 
$$	Q_L(f,g)(z_1) = \nabla_{v_1}\cdot \int \kappa_{1,2}a(v_{1,2}) (\nabla_{v_1}-\nabla_{v_2}) f(z_1) g(z_2) dz_2. 
$$

As in the case of Boltzmann equations, Landau equations can also be derived from Kac's master equations \eqref{NLiouville} in the meanfield limit, and the topics has also drawn a lot of attentions from the community, see, e.g., \cite{Fontbona, FournierKRM, Kleber, Kleber2, FournierG, Carrillo, Tabary1, FengWang} for the spatially homogeneous setting (i.e. the spatial delocalization kernel $\kappa \equiv 1$). In particular, the propagation of chaos and meanfield limits were established for the full range of $\gamma \in [-3,1]$. We are not aware of any works that allow spatial delocalization. Again, like the case of Boltzmann equations, our abstract framework also applies to the present Landau-Kac's program, leading to essentially the strongest possible convergence with the optimal size of chaos.
Precisely, our main results read as follows. 

\begin{theorem}\label{theo-main3} Let $d\ge 2,$ $T> 0$, $\kappa(x)$ be a nonnegative spatial delocalization kernel with $\kappa(-x) = \kappa(x)$, and let $a(v)$ be an interaction kernel that is semi-positive definite. Let $f(t)$ be the nonnegative bounded solution to the Landau equation \eqref{Landau} so that 
	\begin{equation}\label{boundLV12} 
\sup_{t\in [0,T]}\iint_{\DD^2}
	\frac{| \cL_{1,2} f^{\otimes 2}|^2}{f(t,z_1)f(t,z_2)} \; dz_1 dz_2 < \infty,
	\end{equation}	
with the two-body interaction operator $\cL_{1,2}$ defined as in \eqref{defcLN3}. Then, Theorem \ref{theo-grand} holds for the Kac's program \eqref{NLiouville}-\eqref{defcLN3}, yielding the Landau equations with spatially delocalized collisions in the meanfield limit. 
\end{theorem}

Again, we do not require any structural assumption on the spatial delocalization and interaction kernels $\kappa(x), a(v)$, but the fact that the Landau solution exists satisfying the condition \eqref{boundLV12}. 
We end the section with an immediate sufficient condition which ensures the validity of \eqref{boundLV12}, and hence the propagation of chaos in the meanfield limit. 

\begin{lemma}\label{lem-Lan} Let $d\ge2,$ $T> 0$, $\kappa\in L^2+L^\infty$, and $a(v) = |v|^{\gamma+2} (\mathbb{I} - \frac{v\otimes v}{|v|^2})$ with $\gamma > -2-d/2$.
Suppose that the Landau equations \eqref{Landau} have nonnegative bounded solutions $f(t)$ satisfying 
	\begin{equation}\label{assumpLandau} 
\sup_{t\in [0,T]}\Big( \|\langle v\rangle^m f(t)\|_{L^1_z} + \|\partial_v^2 \log f(t)\|_{L^\infty_z}\Big) <\infty,
	\end{equation}	
for some $m>2\gamma+8$. 
Then, the condition \eqref{boundLV12} holds. 
\end{lemma}

The proof of Lemma \ref{lem-Boltz} will be  given in Appendix \ref{app-lems}. The main results in particular cover the full range of physically relevant values of $\gamma \in [-3,1]$ from very soft potentials to hard sphere interactions, including the physical Coulomb interaction (we in fact allow $\gamma$ to be arbitrarily large subject to the existence of such a one-body Landau theory). However, we do not make any attempts to optimize the regularity constraints on the Landau solutions, which may be of an independent interest.

\section{An $L^2$ framework}\label{secL2}

In this section, we shall introduce an $L^2$ framework to establish the propagation of chaos in the meanfield limit, and give the proof of Theorem \ref{theo-grand}. We start from the following simple duality formulation. 

\begin{proposition}\label{prop-dual}
Let $F_N(t)$ be the solution to the Liouville's master equations \eqref{NLiouville} and $f(t)$ be the corresponding kinetic solution. Then, for any $k\ge 1$, $t\ge 0$, and for any test functions $\psi_k(z_{[k]})$, the $k^{th}$-marginal functions $F_{N,k}(t)$ satisfy 
\begin{equation}\label{dual-formk}
	\begin{aligned}
		\langle F_{N,k}(t) - f(t)^{\otimes k}, \psi_k\rangle_{L^2(\DD^k)}  & = \langle F_N(0), \Phi_N(0) \rangle_{L^2(\DD^N)},
	\end{aligned}
\end{equation}
where $\Phi_N$ solves the dual Liouville's master equation $(\partial_t + \cL_N^*)\Phi_N =0$ with the terminal condition  
\begin{equation}\label{PhiT}
	\Phi_N(t) = {{N}\choose{k}}^{-1}\sum_{\sigma_k} (\psi_k(z_{\sigma_k}) - \langle \psi\rangle_k)
	\end{equation}
with $\langle \psi_k \rangle_k = \int_{\DD^k} \psi_k f(t)^{\otimes k}dz_{[k]}$ and the summation taken over all the $k$-element subsets $\sigma_k$ of $[N]$.

\end{proposition} 

\begin{proof}
Since $F_N$ and $\Phi_N$ solve \eqref{NLiouville} and its dual equations, we have 
\begin{equation}\label{idFPhiN}\int_{\DD^N} F_N(t) \Phi_N(t) \; dz_{[N]} = \int_{\DD^N} F_N(0) \Phi_N(0) \; dz_{[N]}
	\end{equation}
for any $t\ge 0$. Therefore, taking the terminal value as in \eqref{PhiT} and noting that $\int_{\DD^N} F_N\; dz_{[N]}=1$, we immediately obtain the proposition. 
\end{proof}

In view of \eqref{dual-formk}, it reduces to study the backward Liouville's master equation with the terminal condition \eqref{PhiT}, and it suffices to deduce bounds on $\Phi_N(0)$ with respect to the probability measure $F_N(0)\; dz_{[N]}$. Precisely, for any test functions $\psi_k(z_{[k]})$ with $\|\psi_k\|_{L^\infty(\DD^k)}\le 1$, we bound 
\begin{equation}\label{mainFk}
|\langle F_{N,k}(t) - f(t)^{\otimes k}, \psi_k\rangle_{L^2(\DD^k)}| 
\le \Big( \int_{\DD^N} \frac{|F_N(0)|^2 }{f_0^{\otimes N}} \; dz_{[N]}\Big)^{1/2} 
\|\Phi_N(0)\|_{L^2_\mu(\DD^N)} \lesssim \|\Phi_N(0)\|_{L^2_\mu(\DD^N)},
\end{equation}
upon using the assumption \eqref{data} on the initial data. The propagation of chaos \eqref{mainchaos} thus follows at once from the vanishing of $\|\Phi_N(0)\|_{L^2_\mu(\DD^N)}$ in the large $N$ limit. Effectively, the key idea lies in the estimate \eqref{mainFk}, which insists that instead of working with the genuine probability measure $F_N(t)$ whose information is little known, we shall work with the factorized probability measure $d\mu_{[N]} = f(t)^{\otimes N}dz_{[N]}$. This leads to {\em the defect of tensorization}, namely the error
of approximating $F_N$ by the factorized product $f^{\otimes N}$, which is computed by 
\begin{equation}\label{errorL} 
	\begin{aligned}
		(\partial_t + \cL_N) f^{\otimes N} 
		&= (\cL_N - \cL_f^{\otimes N})f^{\otimes N}
		= R_N f^{\otimes N}
	\end{aligned}
\end{equation}
leading to the definition \eqref{defectL}. Observe that by orthogonality in $L^2$, the terminal data \eqref{PhiT} at $t=T$ yields 
\begin{equation}\label{ET}
\|\Phi_N(T)\|_{L^2_\mu(\DD^N)} \lesssim \Big(\frac{k}{N}\Big)^{1/2},
\end{equation}
uniformly in $k, N$. The goal is to propagate the vanishing energy from the terminal time $t=T$ to the initial time $t=0$. The natural attempt is to rely on the energy inequality  
\eqref{idEEPhiN}, which we recall  
\begin{equation}\label{idEEPhiNre}
	\frac{d}{dt} \int_{\DD^N} |\Phi_N|^2 \; d\mu_{[N]}  \ge \int_{\DD^N} R_N |\Phi_N|^2 \; d\mu_{[N]}.
\end{equation}
If $R_N = \cO(1)$, the standard Gronwall's inequality would then finish the job, yielding at once $\|\Phi_N(0)\|_{L^2_\mu(\DD^N)} \lesssim \|\Phi_N(T)\|_{L^2_\mu(\DD^N)}\lesssim (\frac{k}{N})^{1/2}$, upon using \eqref{ET}. For a large system of interacting particles, $R_N = \cO(N)$ (due to the double summation in $i,j$; see \eqref{assumpRN}), and therefore the above analysis apparently doesn't apply. A new framework is in order. 

Our main observation is that the tensorization defect $R_N$ is orthogonal in $L^2_\mu$. Indeed, using the orthogonality conditions $\int_{\DD} V_{i,j}\; d\mu_i = \int_{\DD}V_{i,j}\;d\mu_j =0$, we compute 
	\begin{equation}\label{RNL2}
	\begin{aligned}
		\| R_N\|^2_{L^2_\mu(\DD^N)}  &= \frac{1}{(N-1)^2} \sum_{i\not =j} \| V_{i,j}\|_{L^2_\mu(\DD^2)}^2 \le 2 \|V_{1,2}\|_{L^2_\mu(\DD^2)}^2 	,
	\end{aligned}
	\end{equation}
which is finite by our assumptions on the kinetic solution, see Assumption \ref{assmp-main}. Remarkably, it turns out that we are able to compute $R_N$ in $L^p_\mu(\DD^N)$ norms for a sufficiently large $p$ and obtain a quantitative unboundedness of $R_N$ in terms of $p$; namely, $\| R_N\|_{L^p_\mu} \lesssim p$. We may then mimic the classical Yudovich's idea \cite{Yudovich} that was used in his establishing the uniqueness of solutions to the 2D incompressible Euler equations with bounded vorticity (where $R_N$ plays a similar role as the unbounded velocity gradient) to propagate the vanishing energy all the way to $t=0$. Specifically, the following lemma is the key to our framework. 

\begin{lemma}\label{lem-LpRN} Let $R_N$ be the tensorization defect as in Assumption \ref{assmp-main}. Fix an $L\ge 1$, and suppose in addition that $\|V_{1,2}\|_{L^\infty}\le L$. Then, for any $p\ge 2$ so that $4 p^3 L^2 \le N$, there holds 
	\begin{equation}\label{LpRN}
		\| R_N\|_{L^p_\mu(\DD^N)} \le C_T p
	\end{equation}	
	for some universal constant $C_T$ that depends only on the emergent kinetic solution $f$, but is independent of $p, L$, and $N$.  
\end{lemma}
\begin{proof} By definition \eqref{defectL}, we compute 
	\begin{equation}\label{LpRNcomp}
	\|R_N\|_{L^{p}_\mu(\DD^N)}^{p} = \frac{1}{(N-1)^{p}}\sum_{\{i_r\not =j_r\}} \int_{\DD^N} \prod_{r=1}^{p}V_{i_r,j_r} 
	\; d\mu_{[N]}
	\end{equation}
	in which the summation is taken over all the pairs $(i_r,j_r)\in[N]\times [N]$ with $i_r\not =j_r$ for $r = 1,\cdots, p$. Next, we recall that $\int V_{i,j} d\mu_i = \int V_{i,j} d\mu_j =0$ and so the integral vanishes whenever one of indexes $(i_r,j_r)$ is not repeated. Precisely, the non-vanishing terms in the summation are exactly those whose each of the indexes $i_r,j_r$ must appear at least twice. As a result, there are at most $p$ distinct pairs $(i_r,j_r)$ from $2p$ indexes. Let $n$ be the number of distinct pairs $(i_r,j_r)$ so that each index appear at least twice. Clearly, $n\le p$. We claim that, for each fixed $n$, the total number of such distinct pairs is bounded by 
	\begin{equation}\label{bdAnp}
		A_{n,p} \le {{2p}\choose{2n}} (2n-1)!! N^n n^{2(p-n)}
	\end{equation}
	where $(2n-1)!!$ denotes the product of all the odd numbers between $1$ and $2n-1$.  Indeed, to establish the bound \eqref{bdAnp}, we note that there are ${{2p}\choose{2n}}$ ways to fix $2n$ indexes (for $n$ distinct pairs) from the original $2p$ indexes. Once the $2n$ indexes are chosen, we fix the first index and pair the second, giving $(2n-1)!!$ such a pairing. The factor $N^n$ accounts for assigning distinct indexes to the $n$ pairs, while the factor $n^{2(p-n)}$ accounts for pairing the remaining $(2p-2n)$ indexes to one of these $n$ pairs. This proves \eqref{bdAnp}. Next, using ${{2p}\choose{2n}} \le (2p)^{2p-2n}$, $(2n-1)!! \le (2p)^n$, and $n\le p$, we obtain 
\begin{equation}\label{bdAnp1} A_{n,p} \le 2^{2p-n}p^{4p - 3n} N^n.
\end{equation}
	
	Now, going back to \eqref{LpRNcomp}, we bound the integral of $ \prod_{r=1}^{p}V_{i_r,j_r} $ for each term with $n$ distinct pairs $(i_r,j_r)$. In case when $n=p$, we simply use Cauchy-Schwarz's inequality to bound all the terms in $L^2$ norms, while for $n<p$, we first bound all but two of the repeated $V_{i,j}$ in sup norms and the remaining in $L^2$ norms. Specifically, we bound the terms where index $j$ is repeated with multiplicity $q$ as follows
	$$\Big| \int V_{i_1,j} \cdots V_{i_q,j} d\mu_j \Big| \le  L^{q-2} \| V_{i_1,j}\|_{L^2_\mu(\DD_j)}\| V_{i_2,j}\|_{L^2_\mu(\DD_j)} \le C_T L^{q-2},$$
	for some universal constant $C_T$, in which we have used the assumption that $\|V_{i,j}\|_{L^\infty}\le L$. As a result, for each term with $n$ distinct pairs $(i_r,j_r)$, we bound 
	$$\Big| \int_{\DD^N} \prod_{r=1}^{p}V_{i_r,j_r} 
	\; d\mu_{[N]} \Big| \le C_T L^{2(p-n)}. $$
	Combining, we thus obtain 
	$$
	\begin{aligned}
		\|R_N\|_{L^{p}_\mu(\DD^N)}^{p} 
		&\le C_T N^{-p} \sum_{n=1}^p  2^{2p-n}p^{4p - 3n} N^n L^{2(p-n)}
		\\
		&\le C_T (2p)^p \sum_{n=1}^p \Big( 2 p^3 L^2 N^{-1} \Big)^{p-n} 
		\\&\le C_T (2p)^p,
	\end{aligned}
	$$
	provided that $2p^3 L^2N^{-1} \le 1/2$. 
	The lemma thus follows. 
\end{proof}

\begin{proof}[Proof of Theorem \ref{theo-grand}]
We are ready to give the proof of our main results, Theorem \ref{theo-grand}. For convenience, introduce 
$$ E_N(t) = \int_{\DD^N} |\Phi_N|^2 \; d\mu_{[N]}. $$
In view of \eqref{mainFk}, it suffices to prove that $E_N(0)\to 0$. Indeed, from the energy inequality \eqref{idEEPhiNre}, we bound 
 \begin{equation}\label{idEN}
	\frac{d}{dt} E_N(t) \ge \int_{\DD^N} R^{\le L}_N |\Phi_N|^2 \; d\mu_{[N]} + \int_{\DD^N} R^{\ge L}_N |\Phi_N|^2 \; d\mu_{[N]},
\end{equation}
in which $R_N^{\le L}$ and $R_N^{\ge L}$ are defined as in \eqref{defectL} with $V_{i,j}$ being replaced by $V_{i,j}^{\le L}
$ and $V_{i,j}^{\ge L}$, respectively, so that $\| V_{i,j}^{\le L}\|_{L^\infty_\mu} \le L$ and $ \|V_{i,j}^{\ge L}\|_{L^2_\mu} \to 0$ as $L \to \infty$, while retaining the orthogonality in $L^2$ (e.g., placing the cutoff decomposition directly on pair interaction kernels). The vanishing condition is possible, since $\|V_{i,j}\|_{L^2_\mu}\lesssim 1$ by Assumption \ref{assmp-main}. In addition, using the maximum principle provided by Assumption \ref{assump-EE}, we have $\|\Phi_N(t)\|_{L^\infty} \lesssim \|\Phi_N(T)\|_{L^\infty}\le2$, upon recalling \eqref{PhiT} for bounded test functions $\psi_k(z_{[k]})$ with $\|\psi_k\|_{L^\infty(\DD^k)}\le 1$. 
Therefore, following the proof of \eqref{RNL2}, we bound 
$$
\Big| \int_{\DD^N} R^{\ge L}_N |\Phi_N|^2 \; d\mu_{[N]}\Big| \lesssim \| R^{\ge L}_N\|_{L^2_\mu(\DD^N)} \| \Phi_N\|_{L^2_\mu(\DD^N)}\lesssim \eta_LE_N(t)^{1/2},
$$	
where $\eta_L = \|V_{1,2}^{\ge L}\|_{L^2_\mu}$. In what follows, we take $L = N^{1/8}$. On the other hand, for the first integral in \eqref{idEN}, using Lemma \ref{lem-LpRN} for any $2\le p\le N^{1/4}$ (and $L = N^{1/8}$), we bound 
$$
\begin{aligned}
\Big| 
\int_{\DD^N} R^{\le L}_N |\Phi_N|^2 \; d\mu_{[N]} \Big| \le \| R^{\le L}_N\|_{L^p_\mu(\DD^N)} \| \Phi_N\|_{L^{1-1/p}_\mu(\DD^N)} \le C_T p E_N(t)^{1-1/p}.
\end{aligned}
$$	
This proves 
\begin{equation}\label{ineqEN}
	\frac{d}{dt} E_N(t)\ge - C_T p E_N(t)^{1-1/p} - C_T \eta_L E_N(t)^{1/2}
\end{equation}
for $2\le p\le N^{1/4}$. To proceed, let $e_N(t) = E_N(t) + \eta_L^2+ 1/N$ with $L = N^{1/8}$. It follows that 
\begin{equation}\label{ineqEN1}
	\frac{d}{dt}e_N(t) \ge - C_T p e_N(t)^{1-1/p},
\end{equation}
for $2\le p\le N^{1/4}$.
Next, using the classical idea of Yudovich \cite{Yudovich}, we take $p = \max\{2, \log 1/e_N(t)\} $, leading to 
$$	\frac{d}{dt}e_N(t) \ge - C_T e_N(t) (2 + \log 1/e_N(t)).$$
This yields $e_N(t)\le C_T (e_N(T))^{e^{-C_T(T-t)}}$ for all $t\in [0,T]$, which gives 
\begin{equation}\label{rate} E_N(t) \le C_T \Big[ E_N(T) + \eta_L^2 + \frac1N\Big]^{e^{-C_T(T-t)}}.\end{equation}
Finally, recalling the bound \eqref{ET} on the terminal data, we have $E_N(T) \lesssim k/N$. This yields the desired estimates on $E_N(t)$, therefore completing the proof of the main results, Theorem \ref{theo-grand}, upon recalling $\eta_L = \|V_{1,2}^{\ge L}\|_{L^2_\mu}$ with $L = N^{1/8}$. 	
\end{proof}

\section{Proof of the main results}\label{sec-detail}

In this section, we shall complete the proof of our main results for the three applications presented in the introduction, namely verifying the two Assumptions \ref{assmp-main}-\ref{assump-EE} for each case. The corresponding theorems are a direct application of Theorem \ref{theo-grand}. As will be clear in this section, the $L^2$ boundedness of the two-body interaction defects dictates the state of the art on this subject for each application.

\subsection*{Newtonian dynamics.}

First of all, as the Liouville equation \eqref{NLiouville}-\eqref{defcLN} is a transport-diffusion equation, the classical maximum principle holds for both direct and dual equations. In addition, for any dual solution $\Phi_N$ to the dual equation $(\partial_t+\cL_N^*)\Phi_N = 0$, a direct calculation yields 
\begin{equation}\label{idEPhiN}\frac{d}{dt} \int_{\DD^N} |\Phi_N|^2 \; d\mu_{[N]}  = \int_{\DD^N} R_N |\Phi_N|^2 \; d\mu_{[N]} + \nu \sum_{i=1}^N\int_{\DD^N} |\nabla_{v_i}\Phi_N|^2 d\mu_{[N]}
\end{equation}
in which we recall that $d\mu_{[N]} = f(t)^{\otimes N}dz_{[N]}$ with $(\partial_t + \cL_N)f^{\otimes N} = R_N f^{\otimes N}$. This verifies Assumption \ref{assump-EE} for the Newtonian dynamics. Note that the last term in the energy identity is favorable, since $\nu\ge 0$, however not used in the present analysis. 

Next, we verify Assumption \ref{assmp-main}. Recalling Liouville's operator \eqref{defcLN} for the Newtonian dynamics, we compute
$$
R_N= \frac{1}{f^{\otimes N}}(\cL_N - \cL_f^{\otimes N}) f^{\otimes N} = \frac{1}{N-1}\sum^N_{i\not =j} (K_{i,j}- K[f](x_i) ) \cdot \nabla_{v_i} \log f(z_i)
.$$
Namely, $R_N$ is of the form \eqref{assumpRN} with  
$V_{i,j} = (K_{i,j}- K[f](x_i)) \cdot \nabla_{v_i} \log f(z_i).$ Clearly, $V_{i,j}$ satisfies the orthogonality conditions $\int V_{i,j}d\mu_i = \int V_{i,j}d\mu_j=0$. In addition, we compute 
$$
\begin{aligned}
\| V_{1,2}\|_{L^2_\mu}^2 
&=  \iint
\Big|(K_{1,2}- K[f](x_1)) \cdot \nabla_{v_1} \log f(z_1)\Big|^2 \; f(z_1)f(z_2)dz_1 dz_2
\\
&=  \iint
\Big|K_{1,2}\cdot \nabla_{v_1} \log f(z_1)\Big|^2 \; f(z_1)f(z_2)dz_1 dz_2 - \int
\Big|K[f](x_1)\cdot \nabla_{v_1} \log f(z_1)\Big|^2 \; f(z_1)dz_1 
\end{aligned}
$$
upon using $\int K_{1,2} f(z_2)\; dz_2 = K[f](x_1)$. This yields 
$$
\begin{aligned}
	\| V_{1,2}\|_{L^2_\mu}^2 
\le  \iint
	\Big|K_{1,2}\cdot \nabla_{v_1} \log f(z_1)\Big|^2 \; f(z_1)f(z_2)dz_1 dz_2,
\end{aligned}
$$
which is finite by the assumption \eqref{boundK12}. This completes the verification of Assumptions  \ref{assmp-main}-\ref{assump-EE}, and therefore, the proof of Theorem \ref{theo-main1} as an application of Theorem \ref{theo-grand}.

\subsection*{Boltzmann-Kac's program.}

Next, we verify the framework for Boltzmann-Kac's program, namely for the Kac's master equations \eqref{NLiouville} with the many-body linear operator  \eqref{defcLN2}. First of all, 
the maximum principle for Kac's master equations is classical, see, e.g.,  \cite{MischlerMouhot, Heydecker, Fournier}.
Let us check the energy inequality for the dual solutions. We first claim that the Kac's two-body interaction operator $\cL_{i,j}$ is self-adjoint in $L^2(\DD^2)$ (with the usual Lebesgue measure): namely, 
	\begin{equation}
	\label{adjointBK} 
	\begin{aligned}
		\langle \cL_{i,j} F, G\rangle_{L^2(\DD^2)} 
		&= \langle \cL_{i,j} F, G\rangle_{L^2(\DD^2)},
	\end{aligned}
\end{equation}
for any smooth functions $F,G$. Indeed, recalling \eqref{defcLN2}, we compute  
	$$\begin{aligned}
		\langle \cL_{i,j} F, G\rangle_{L^2(\DD^2)} = 
		\int B(v_{i,j}\cdot \omega) \Big[ F(v_i',v_j') - F(v_i,v_j)\Big] G(v_i,v_j) \; d\omega dv_i dv_j
	\end{aligned}
	$$
	Next, noting that $v'_{i,j}\cdot \omega = -v_{i,j}\cdot \omega$ and $B(-\theta) = B(\theta)$, we compute 
	$$
	\begin{aligned}
		\int B(v_{i,j}\cdot \omega) F(v_i',v_j') G(v_i,v_j)d\omega dv_i dv_j
		& = \int B(v'_{i,j}\cdot \omega) F(v_i',v_j') G(v_i,v_j)d\omega dv_i dv_j
		\\
		& = \int B(v_{i,j}\cdot \omega) F(v_i,v_j) G(v'_i,v'_j)d\omega dv_i dv_j
	\end{aligned}$$
	upon making the change of variables $(v_i,v_j) \mapsto (v_i',v_j')$. The claim \eqref{adjointBK} thus follows. Using the duality \eqref{adjointBK} and recalling that $d\mu_{[N]} = f(t)^{\otimes N}dz_{[N]}$ with $(\partial_t + \cL_N)f^{\otimes N} = R_N f^{\otimes N}$, we obtain 
	\begin{equation}\label{idEE}
	\frac{d}{dt} \int_{\DD^N} |\Phi_N|^2 \; d\mu_{[N]}  = \int_{\DD^N} R_N |\Phi_N|^2 \; d\mu_{[N]}+\mathcal{D}_N[\Phi_N],
\end{equation}
where the energy dissipation is computed by 
$$
\begin{aligned}
\mathcal{D}_N[\Phi_N]  &= -\int_{\DD^N} (\cL_N |\Phi_N|^2 - 2\Phi_N \cL_N \Phi_N) \; d\mu_{[N]}
\\&= \frac{1}{N-1}\sum_{i\not =j}\int_{\DD^N}\int_{\mathbb{S}^{d-1}} \kappa_{i,j}B(v_{i,j}\cdot \omega) \Big| \Phi_N(v_{[N]}^{i,j}) - \Phi_N(v_{[N]})\Big|^2 \; d\omega d\mu_{[N]}
\end{aligned}
$$
which is in particular non-negative, since $\kappa, B\ge 0$. This verifies Assumption \ref{assump-EE}. 

Next, we verify Assumption \ref{assmp-main}. Upon recalling the Kac's linear operator  \eqref{defcLN2}, it follows from a direct calculation that the tensorization defect $R_N$ is of the form \eqref{defectL} with 
	\begin{equation}\label{defVijB}V_{i,j} =  \frac{1}{f(z_i)f(z_j)}
	\Big[\cL_{i,j} f^{\otimes 2} - \cL_f[f](z_i) f(z_j) -  f(z_i)\cL_f[f](z_j)\Big].
\end{equation}
The orthogonality follows from the fact that 
$\int \cL_{i,,j}f^{\otimes 2} dz_j = \cL_f[f](z_i)$ and $\int \cL_f[f](z_i)\;dz_i=0$ for any $i\not =j$. In addition, we compute 
$$ \| V_{1,2}\|_{L^2_\mu}^2 =  \iint
	\Big| \cL_{1,2} f^{\otimes 2} - \cL_f[f](z_1) f(z_2) -  f(v_1)\cL_f[f](z_2)\Big|^2 \;\frac{dz_1 dz_2}{f(z_1)f(z_2)}.
$$
Using again $\int \cL_{1,2}f^{\otimes 2} dz_2 = \cL_f[f](z_1)$ and $\int \cL_f[f](z_1)\;dz_1=0$, and expanding the above expression, we obtain 
\begin{equation}\label{upBV12} \| V_{1,2}\|_{L^2_\mu}^2 =  \iint
	\frac{| \cL_{1,2} f^{\otimes 2}|^2}{f(z_1)f(z_2)} \; dz_1 dz_2 - 2\int \frac{|\cL_f[f](z_1)|^2}{f(z_1)} \;dz_1 \le \iint
	\frac{| \cL_{1,2} f^{\otimes 2}|^2}{f(z_1)f(z_2)} \; dz_1 dz_2,
\end{equation}
which is finite by the assumption \eqref{boundBV12}. This completes the verification of Assumptions  \ref{assmp-main}-\ref{assump-EE}, and therefore, the proof of Theorem \ref{theo-main2} as an application of Theorem \ref{theo-grand}.

\subsection*{Landau-Kac's program.}

Finally, we verify the framework for Landau-Kac's program, namely for the Kac's master equations \eqref{NLiouville} with the many-body linear operator \eqref{defcLN3}. The proof is in fact very similar to the case of Boltzmann equations. Indeed, the maximum principle has been proved, e.g., in \cite{Carrillo, FengWang}, while the duality \eqref{adjointBK} and energy identity \eqref{idEE} remain valid with the energy dissipation computed by 
$$
\begin{aligned}
	\mathcal{D}_N[\Phi_N]  &= -\int_{\DD^N} (\cL_N |\Phi_N|^2 - 2\Phi_N \cL_N \Phi_N) \; d\mu_{[N]}
	\\&= \frac{1}{N-1}\sum_{i\not =j}\int_{\DD^N} \kappa_{i,j}(\nabla_{v_i}-\nabla_{v_j})\Phi_N \cdot a(v_{i,j})(\nabla_{v_i}-\nabla_{v_j})\Phi_N\;  d\mu_{[N]}.
\end{aligned}
$$
The energy dissipation term $\mathcal{D}_N[\Phi_N]$ is again non-negative, since $\kappa\ge0$ and $a(v)$ is semi-positive definite. This verifies Assumption \ref{assump-EE}. As for the verification of Assumption \ref{assmp-main}, we note that similarly to the case of Boltzmann equations, 
\begin{equation}\label{defVijL}V_{i,j} =  \frac{1}{f(z_i)f(z_j)}
	\Big[\cL_{i,j} f^{\otimes 2} - \cL_f[f](z_i) f(z_j) -  f(z_i)\cL_f[f](z_j)\Big],
\end{equation}
which is identical to the Boltzmann case. The orthogonality and the $L^2$ boundedness of $V_{i,j}$ follows identically.  
This completes the proof of Theorem \ref{theo-main3}.

\appendix 
\section{Two-body interactions}\label{app-lems}

In this Appendix, we give the proof of Lemmas \ref{lem-Boltz} and \ref{lem-Lan}. 

\begin{proof}[Proof of Lemma \ref{lem-Boltz}]
We shall verify the condition \eqref{boundBV12} under the assumptions of Lemma \ref{lem-Boltz}. By definition, we note 	
	$$
	\cL_{1,2} f^{\otimes 2} = \kappa_{1,2}|v_1-v_2|^\gamma \int_{\mathbb{S}^{d-1}} b(\omega) [f_1'f_2' - f_1f_2] \; d\omega  
	$$
	with the common notation $f_i = f(z_i)$ and $f_i' = f(z_i')$. Since $b\in L^1$, we bound 
$$
|\cL_{1,2} f^{\otimes 2}|^2 \le \|b\|_{L^1} \kappa_{1,2}|v_1-v_2|^{2\gamma} \int_{\mathbb{S}^2} |b(\omega)| [f_1'f_2' - f_1f_2]^2 \; d\omega  
$$
and therefore, 	
\begin{equation}\label{intI}
I_B =  
	\iint_{\DD^2}
	\frac{| \cL_{1,2} f^{\otimes 2}|^2}{f_1f_2} \; dz_1 dz_2
\le  \|b\|_{L^1} \iint_{\DD^2}\int_{\mathbb{S}^2} |b(\omega)|\kappa_{1,2}^2|v_1-v_2|^{2\gamma} 
\frac{|f_1'f_2' - f_1f_2|^2}{f_1f_2}  \; d\omega dz_1 dz_2. 
\end{equation}
Expanding the square $|f_1'f_2' - f_1f_2|^2$ and noting that $dz_1'dz_2' = dz_1 dz_2$, we obtain  
$$
I_B 
\le  \|b\|_{L^1} \iint_{\DD^2}\int_{\mathbb{S}^2} |b(\omega)|\kappa_{1,2}^2|v_1-v_2|^{2\gamma} 
\Big[ \frac{f_1f_2}{f_1'f_2'} - 1\Big] f_1f_2  \; d\omega dz_1 dz_2. 
$$
Next, using the upper and lower bounds $ce^{-\beta_1|v|^2 } \le f(z)\le Ce^{-\beta_2|v|^2}$ and the energy conservation that $|v_1'|^2 + |v_2'|^2 = |v_1|^2 + |v_2|^2$, we drop the negative loss term and simply bound 
$$
I_B 
\le C^4 c^{-2} \|b\|_{L^1} \iint_{\DD^2}\int_{\mathbb{S}^2} |b(\omega)|\kappa_{1,2}^2|v_1-v_2|^{2\gamma} e^{-(2\beta_2-\beta_1) (|v_1|^2 + |v_2|^2)}  \; d\omega dz_1 dz_2. 
$$
Since $2\beta_2>\beta_1$ (by assumption), the integrand decays rapidly in $v_1, v_2$ (and periodic in $x_1, x_2$) and so the integrability is valid, provided that $\gamma>-d/2$. It remains to treat the case when $\gamma\le -d/2$, for which the above upper bound is infinite due to the singularity of $|v_1-v_2|^{2\gamma}$ at $v_1 = v_2$. It suffices to focus on the case when $|v_1-v_2| \le 1$, since otherwise the integral is already bounded. In this case, under the additional assumption \eqref{assumpsing} on the boundedness of $ \partial_v^2 \log f(t)$, we bound 
$$ \Big| \frac{f_1f_2}{f_1'f_2'} - 1\Big| \lesssim |v_1-v_2|^2.$$
Therefore, returning to \eqref{intI}, we obtain 
$$
I_B 
\lesssim  \|b\|_{L^1} \iint_{\DD^2}\int_{\mathbb{S}^2} |b(\omega)||v_1-v_2|^{2\gamma+4} e^{-(2\beta_2-\beta_1) (|v_1|^2 + |v_2|^2)}  \; d\omega dz_1 dz_2, 
$$
which is finite, provided that $2\gamma + 4 > -d$. The lemma thus follows.   
\end{proof}

\begin{proof}[Proof of Lemma \ref{lem-Lan}]
	We shall verify the condition \eqref{boundLV12} under the assumptions of Lemma \ref{lem-Lan}. By definition, we compute 	
	$$
	\frac{1}{f_1f_2}\cL_{1,2} f^{\otimes 2} =  	\frac{\kappa_{1,2}}{f_1f_2}(\nabla_{v_1}-\nabla_{v_2}) \cdot (a(v_{1,2}) (\nabla_{v_1}-\nabla_{v_2}) f_1f_2)
	$$
with $a(v) = |v|^{\gamma+2} (\mathbb{I} - \frac{v\otimes v}{|v|^2})$. Using the boundedness assumption on $\partial_v^2 \log f$, we note that 
$$
\begin{aligned}
\frac{1}{f_1f_2}|
(\nabla_{v_1}-\nabla_{v_2}) f_1f_2) 
|  &= |\nabla_{v_1} \log f_1 - \nabla_{v_2}\log f_2|\lesssim |v_1-v_2|.
\end{aligned}
$$
Therefore, expanding the derivatives in the above expression of $\cL_{1,2} f^{\otimes 2}$, we obtain 
\begin{equation}\label{bdL} \frac{1}{f_1f_2}|\cL_{1,2} f^{\otimes 2}| \lesssim |v_1-v_2|^{\gamma+2} + |v_1 - v_2|^{\gamma+4}. 
\end{equation}
Returning to \eqref{boundLV12}, we bound 

\begin{equation}\label{intIL}
	I_L =  
	\iint_{\DD^2}
	\frac{| \cL_{1,2} f^{\otimes 2}|^2}{f_1f_2} \; dz_1 dz_2
\lesssim \iint_{\DD^2}\kappa_{1,2}^2(|v_1-v_2|^{2\gamma+4} + |v_1-v_2|^{2\gamma+8}) 
f_1f_2\; dz_1 dz_2. 
\end{equation}
Since $\|\langle v\rangle^m f(t)\|_{L^1_z} $ is finite for $m>2\gamma+8$ (by assumption), the integral is finite for $|v_1-v_2|\ge 1$. On the other hand, when $|v_1-v_2|\le 1$, we simply bound $f$ in sup norm, provided that $2\gamma+4 >-d$.  
This proves the lemma. 
\end{proof}

\bigskip
\noindent
{\bf Acknowledgments.} The author is greatly indebted to Thierry Bodineau and Phan Th\`anh Nam for numerous inspiring discussions on the subject. This work was carried out during the author's visit to the Institut des Hautes \'Etudes Scientifiques, whose hospitality is greatly acknowledged. The research was supported in part by the NSF grant DMS-2349981 and a Simons Foundation fellowship. 

\bigskip
\noindent
{\bf AI Disclosure.} No AI tools were used in developing and completing this work. 


\end{document}